\documentclass[12pt]{amsart}
\usepackage{amssymb}
\IfFileExists{dsfont.sty}{\usepackage{dsfont}}{}
\providecommand{\mathds}[1]{\mathbf{#1}}
\usepackage{enumerate,color}
\usepackage{graphicx}
\usepackage[text={6in,9in},centering]{geometry}
\usepackage{subcaption}
\usepackage{epstopdf}

\theoremstyle{plain}
  \newtheorem{thm}{Theorem}[section]
  \newtheorem{cor}[thm]{Corollary}
  \newtheorem{lem}[thm]{Lemma}
  
\theoremstyle{definition}
  
  \newtheorem{exmp}{Example}
  \newtheorem{clm}{Claim}
\theoremstyle{remark}

\def\R{\mathbb{R}}

\def\D{\mathcal{D}}

\newcommand{\bv}{\mathbf{v}}
\newcommand{\bu}{\mathbf{u}}

\begin{document}

\title[Uncertainty principles on fractal squares]{Uncertainty principles on fractal squares}

\author{Yifei Gu}
\address{Department of Mathematics, East China Normal University, No. 500, Dongchuan Road, Shanghai 200241, P. R. China}

\email{52275500012@stu.ecnu.edu.cn}

\author{Jun Jie Miao}
\address{Department of Mathematics, East China Normal University, No. 500, Dongchuan Road, Shanghai 200241, P. R. China}

\email{jjmiao@math.ecnu.edu.cn}

\begin{abstract}
In this paper, we study the fractal uncertainty principle on fractal
squares in $\mathbb{R}^2$. Let $E_1,E_2$ be fractal squares generated by digit sets
$\mathcal D_1,\mathcal D_2\subset\{0,1,\dots,N-1\}^2$, equipped with
the  uniform self-similar measures. Under a nonorthogonality condition
on $\mathcal D_1,\mathcal D_2$, we provide a fractal uncertainty principle with a
positive exponent for the associated Fourier integral operator. We also
show that the condition is sharp, that is,  if $E_1$ and $E_2$ are orthogonal,
then the operator norm equals $1$ for every $h>0$, and this occurs
exactly when the two fractal squares lie on perpendicular lines.
\end{abstract}

\maketitle

\section{Introduction}

\subsection{Self-similar sets and measures}
The dimension theory of self-similar sets has a long history and is by
now well developed; see \cite{BSS23,Fal14,FH09,Hoch14,Hut81,Moran46}. In particular,
Hochman \cite{Hoch14} settled the dimension problem for overlapping sets
via entropy methods, and Shmerkin \cite{Shm19} proved Furstenberg's intersection conjecture by applying the $L^q$-dimension theory of self-similar measures; see also \cite{Wu19} for a different approach.  However, these results are primarily dimensional, and the proofs rest on entropy, counting, and additive-combinatorial arguments. By contrast, the fine analytic properties
of self-similar sets---the behavior of their Fourier transforms and
associated spectral measures---remain far less understood, and the
uncertainty principles they satisfy are consequently much less complete
than their dimensional counterparts.

Recall that a \emph{self-similar iterated function system} (IFS) is a
collection of similarities $\{S_i\}_{i=1}^m$ (with $m\ge 2$) on
$\mathbb R^d$, where each $S_i$ has ratio $r_i\in(0,1)$. By Hutchinson's
theorem \cite{Hut81}, there exists a unique non-empty compact set $E$,
called a \emph{self-similar set}, such that
\begin{equation}\label{eqn_attrE}
E=\bigcup_{i=1}^m S_i(E).
\end{equation}
Given a probability vector $\mathbf p=(p_1,\dots,p_m)$
with $p_i\ge 0$ and $\sum_i p_i=1$, there exists a unique Borel
probability measure $\mu_{\mathbf p}$ satisfying
\begin{equation}\label{ssm}
\mu_{\mathbf p}=\sum_{i=1}^{m}p_i\,\mu_{\mathbf p}\circ S_i^{-1},
\end{equation}
called a \emph{self-similar measure}. Let $s>0$ be the unique solution of
$$
\sum_{i=1}^{m}r_i^{s}=1,
$$
and $s$ is called the \emph{similarity dimension}.

We say a Borel measure $\mu$ is \emph{Ahlfors $s$-regular} if there
exists $C_R\ge 1$ such that
$$
C_R^{-1}r^s\le \mu(B(x,r))\le C_R\,r^s,
\qquad x\in\operatorname{supp}\mu,\quad 0<r<\operatorname{diam}(\operatorname{supp}\mu).
$$
Under the open set condition (OSC), first introduced by Moran
\cite{Moran46}, the $s$-dimensional Hausdorff measure of $E$ satisfies
$0<\mathcal H^s(E)<\infty$ \cite{Hut81,Moran46}, and Hutchinson
\cite{Hut81} proved that
$$
\dim_H E=\max_{\mathbf p}\dim_H\mu_{\mathbf p}=s.
$$
The maximum is uniquely attained at the natural weight
$\mathbf p=(r_1^s,\dots,r_m^s)$; the corresponding measure
$\mu_{\mathbf p}$ is Ahlfors $s$-regular and coincides with the
normalized restriction of $\mathcal H^s$ to $E$.
We refer the  reader to \cite{BSS23,Fal14} for the  background reading.

  In this paper, we study the fractal uncertainty principle for a special
class of self-similar sets, called \emph{fractal squares}. Let $N\ge 2$
be an integer and let $\mathcal{D}\subset\{0,1,\dots,N-1\}^2$ with
$\#\mathcal{D}\ge 2$. The maps
$$
S_d(x)=\frac{1}{N}(x+d),\qquad d\in\mathcal{D},
$$
form a self-similar IFS, and its attractor $E(N,\mathcal{D})\subset[0,1]^2$
is called a \emph{fractal square} of order $N$ with digit set
$\mathcal{D}$. Since all ratios equal $N^{-1}$, the similarity dimension
is
$$
s=\frac{\log(\#\mathcal{D})}{\log N}.
$$
Note that $E(N,\mathcal{D})$ satisfies the open set condition with $U=(0,1)^2$. Hence the
uniform weight vector $p_d=(\#\mathcal{D})^{-1}$ coincides with the
natural weight $r_d^s=N^{-s}$, and the measure $\mu$ given by
\eqref{ssm} with this weight is exactly the normalised restriction of
$\mathcal{H}^s$ to $E(N,\mathcal{D})$; consequently $\mu$ is Ahlfors
$s$-regular and doubling.

Fractal squares are among the simplest fractals in the plane, and they
have served as a test ground for a range of questions, including
connected components and cut structure
\cite{LauLuoRao2013,RuanWang2017,Xiao21}, gap sequences
\cite{LiangRuan19}, Lipschitz classification
\cite{LuoLiu2016,RaoWangWen2017,RaoWangZhu2018}, and quasisymmetric
rigidity \cite{BonkMerenkov2013}. Currently, most of the existing literature on the
fractal uncertainty principle is set on $\R$; fractal squares
provide a genuinely two-dimensional class of fractals on which the
principle can be studied. Their rigid multiscale structure is what makes
them suitable for this purpose.

\subsection{Fractal uncertainty principles}
The fractal uncertainty principle (FUP) was introduced by Dyatlov and
Zahl \cite{DZ16}, motivated by the study of spectral gaps for convex
co-compact hyperbolic surfaces. An early application concerns resonances
for open quantum maps \cite{DJ17}. This link was later exploited in a
different form by Bourgain and Dyatlov \cite{BD17,BD18}, who combined
Fourier-decay information about the trapped set with an FUP to obtain a
gap in the resonance spectrum. Further applications include the full
support of semiclassical measures and control of eigenfunctions
\cite{DJ18b,DJN22}, control and decay estimates for Schr\"odinger and
damped-wave equations \cite{Ji17,Ji18}, and estimates for transfer
operators \cite{DZ20}. We refer the reader to \cite{Dy19} for a survey
of the fractal uncertainty principle.

Let
$$
\mathcal F_h f(\xi)=(2\pi h)^{-\frac{1}{2}}\int_{\mathbb R}e^{-ix\xi/h}f(x)\,dx
$$
be the unitary semiclassical Fourier transform. Roughly speaking, FUP
asserts that no function can be concentrated near a fractal set in both
position and frequency. Formally, for $h$-dependent families of sets
$X,Y\subset\mathbb R$, we say that $X$ and $Y$ satisfy \emph{FUP with exponent
$\beta\ge 0$} if
$$
\|\mathbf 1_X\mathcal F_h\mathbf 1_Y\|_{L^2(\mathbb R)\to L^2(\mathbb R)}
=\mathcal O(h^\beta),\qquad h\to 0.
$$

Let $\Lambda\subset[0,1]$ be a closed set with $\dim_H \Lambda=\delta$, which supports  a Ahlfors $s$-regular measure. For \(h>0\), let $\Lambda(h)=\{x\in\mathbb R:\ \operatorname{dist}(x,\Lambda)\le h\} $ be the \(h\)-neighbourhood of \(\Lambda\).  The regularity yields the \emph{volume
bound}
$$
\operatorname{vol}\bigl(\Lambda(h)\bigr)\le C\,h^{1-\delta},
\qquad h\in(0,1).
$$
Combining it with H\"older's inequality,
$$
\bigl\|\mathbf 1_{\Lambda_1(h)}\mathcal F_h\mathbf 1_{\Lambda_2(h)}\bigr\|
\le h^{-\frac{1}{2}}\sqrt{\operatorname{vol}(\Lambda_1(h))\operatorname{vol}(\Lambda_2(h))}
\le C\,h^{\frac{1}{2}-\delta},
$$
and with the trivial bound
$\|\mathbf 1_{\Lambda_1(h)}\mathcal F_h\mathbf 1_{\Lambda_2(h)}\|\le 1$
from $\|\mathcal F_h\|_{L^2\to L^2}=1$, we obtain the  basic  FUP
exponent
$$
\beta_0=\max\Bigl\{0,\ \tfrac12-\delta\Bigr\}.
$$

A natural question is whether $\beta_0$ can be improved. For general
$\delta$-regular sets in $\R$, Bourgain and Dyatlov \cite{BD18}
proved FUP with some $\beta>0$ when $\delta<1$, and Dyatlov and Jin
\cite{DJ18a} showed that one may take $\beta>\tfrac12-\delta$ for all
$\delta>0$ via Dolgopyat's method. Both results use finer information
about the fractal structure of the set than the volume bound alone, but
they do not make $\beta$ explicit: it depends on $\delta$ and $C_R$ in a
way that is not quantified.

The higher-dimensional case remains far from complete. Already in
dimension two, the $h$-neighbourhoods of two orthogonal line segments
show that $\beta_0$ cannot be improved when $\delta=1$; see \cite{BD18,DJ18a}. Recently, Backus--Leng--Tao \cite{BLT25} extended
Dolgopyat's method to $\mathbb R^d$ and proved a positive-exponent FUP
for Ahlfors--David regular sets under a nonorthogonality condition,
while Cohen \cite{Co25} introduced line porosity and proved FUP for
line-porous sets in higher dimensions. These results again give only a
non-explicit exponent, and in \cite{BLT25} nonorthogonality enters as a
sufficient hypothesis; whether it is also necessary was not addressed.

Fractal squares are the simplest self-similar sets in the plane, and
their digit structure makes both questions tractable. In this paper, we
study the fractal uncertainty principle for two-dimensional fractal
squares and (i) obtain an explicit exponent $\varepsilon_0$ in terms of
$N$, $\#\mathcal{D}_1$, $\#\mathcal{D}_2$; (ii) show that
nonorthogonality is also necessary: if $E_1,E_2$ are orthogonal, the
operator norm equals $1$ for all $h>0$.

\section{Uncertainty principles on fractal squares}\label{sec 2}
Throughout the rest of the paper, we fix an integer $N\ge 2$ and digit
sets $\mathcal{D}_1,\mathcal{D}_2\subset\{0,1,\dots,N-1\}^2$. For
$i=1,2$, we write $n_i=\#\mathcal{D}_i\ge 2$ and
$E_i=E(N,\mathcal{D}_i)$. The dimension of the fractal square $E_i$ is
$$
\dim_H E_i=\delta_i=\frac{\log n_i}{\log N}.
$$
 Let $\mu_i=\mu_{\mathbf p_i}$ be the uniform self-similar
measure on $E_i$, that is, the measure from \eqref{ssm} with the weight
vector $\mathbf p_i=(\frac{1}{n_i},\dots,\frac{1}{n_i})$; equivalently, $\mu_i$ is the
normalised restriction of $\mathcal{H}^{\delta_i}$ to $E_i$.

We say that $E_1$ and $E_2$ are \emph{nonorthogonal} if there exist
$d,d'\in\mathcal{D}_1$ and $e,e'\in\mathcal{D}_2$ such that
$\langle d-d',e-e'\rangle\ne0$; otherwise, we say that they are
\emph{orthogonal}. This is a key condition to study the fractal uncertainty on fractal squares.  Define the operator $\mathcal{B}_h:L^2(E_2,\mu_2)\to L^2(E_1,\mu_1)$ by
$$
(\mathcal{B}_h f)(x)=\int_{E_2}\exp\Bigl(\frac{i\langle x,y\rangle}{h}\Bigr)
f(y)\,d\mu_2(y),\qquad x\in E_1.
$$
Since $\mu_2$ is a probability measure, $|\mathcal{B}_h f(x)|\le\|f\|_{L^1}\le\|f\|_{L^2}$
for every $x\in E_1$, so the integral is well defined for $f\in L^2$.

Under this nonorthogonality condition, we obtain a positive FUP exponent.
\begin{thm}\label{FUP}
If $E_1$ and $E_2$ are nonorthogonal, then there exist constants $C>0$
and $\varepsilon_0>0$ such that
$$
\|\mathcal{B}_h\|_{L^2(E_2,\mu_2)\to L^2(E_1,\mu_1)}\le Ch^{\varepsilon_0},
\qquad h\in(0,1).
$$
\end{thm}

The following result shows that the nonorthogonality assumption in
Theorem~\ref{FUP} is sharp. See Example \ref{exp1}.

\begin{thm}\label{thm1}
If $E_1$ and $E_2$ are orthogonal, then
$$
\|\mathcal{B}_h\|_{L^2(E_2,\mu_2)\to L^2(E_1,\mu_1)}=1,
\qquad h>0.
$$
Moreover, $E_1$ and $E_2$ are orthogonal if and only if there exist
perpendicular lines $\ell_1,\ell_2$ with $E_1\subset\ell_1$ and
$E_2\subset\ell_2$.
\end{thm}

When both self-similar sets lie in $\R$,   \(E_1\) and \(E_2\) are
automatically nonorthogonal.  Hence the following conclusion is an
immediate consequence of Theorem~\ref{FUP}.
\begin{cor}
Let $N\ge 2$ and let $\mathcal{D}_i\subset\{0,1,\dots,N-1\}$ with
$\#\mathcal{D}_i\ge 2$, $i=1,2$. Let $E_i=E(N,\mathcal{D}_i)\subset
\mathbb{R}$ be the associated self-similar sets, and let $\mu_i$ be the
uniform self-similar measure on $E_i$.   Then there exist constants $C$, $\varepsilon_0 > 0$ such that
$$
\|\mathcal{B}_h\|_{L^2(E_2,\mu_2) \rightarrow L^2(E_1,\mu_1)} \leq Ch^{\varepsilon_0}, \qquad h\in(0,1).
$$
\end{cor}

 To prove Theorem~\ref{FUP}, we first prove a special case in which the
scale $h$ runs over a geometric sequence and the sets are rescaled by a
parameter $\lambda$. For $\lambda>0$, let $E(N,\lambda\mathcal{D})$ be the unique nonempty
compact set satisfying
$$
E(N,\lambda\mathcal{D})=\frac1N\bigl(E(N,\lambda\mathcal{D})+\lambda\mathcal{D}\bigr).
$$
This extends the notation $E(N,\mathcal{D})$ to scaled digit sets. Since
$\lambda E(N,\mathcal{D})$ satisfies \eqref{eqn_attrE}, the
uniqueness of the attractor gives
$$
E(N,\lambda\mathcal{D})=\lambda E(N,\mathcal{D}).
$$

Choose an integer $q\ge 1$ with $N^q>256\pi N^3$, set $\kappa=3q$ and
$M=N^\kappa$, and fix $\lambda\in(M^{-\frac{1}{2}},1]$. For $i=1,2$, let
$E_i(\lambda)=E(N,\lambda\mathcal{D}_i)$ with uniform self-similar measure
$\mu_i^\lambda$, and recall that
$$
\delta_i=\frac{\log n_i}{\log N},\qquad n_i=\#\mathcal{D}_i.
$$

\begin{thm}\label{thm:lambdaD}
If $E_1(\lambda)$ and $E_2(\lambda)$ are nonorthogonal, then for all $h=M^{-K}$ with
$K\in\mathbb{N}$,
$$
\|\mathcal{B}_h\|_{L^2(E_2(\lambda),\mu_2^\lambda)\to L^2(E_1(\lambda),\mu_1^\lambda)}\le C\,h^{\varepsilon_0},
$$
where
$$
\varepsilon_1=\frac{1}{256\pi^2 N^4 M^{2(\delta_1+\delta_2)+2/3}},\quad
\varepsilon_0=\frac{-\log(1-\varepsilon_1)}{2\log M},\quad
C=(1-\varepsilon_1)^{-1}.
$$
The constants $C$ and $\varepsilon_0$ are independent of $\lambda$ and
$K$.
\end{thm}

The following example shows that the orthogonal case in
Theorem~\ref{thm1} is nonempty, and illustrates the conclusion
$\|\mathcal{B}_h\|=1$.

\begin{exmp}\label{exp1}
Let $N=6$ and
\begin{equation}\label{def_D1D2}
\mathcal{D}_1=\{(0,0),(1,2),(2,4)\},\qquad
\mathcal{D}_2=\{(0,2),(2,1),(4,0)\}.
\end{equation}
Since every $d,d'\in\mathcal{D}_1$ and $e,e'\in\mathcal{D}_2$ satisfy
$\langle d-d',e-e'\rangle=0$,  the corresponding fractal squares $E_1=E(N,\mathcal{D}_1)$ and $E_2=E(N,\mathcal{D}_2)$ are orthogonal; see Figure \ref{fig:group2}. By Theorem~\ref{thm1},
$$
\|\mathcal{B}_h\|_{L^2(E_2,\mu_2)\to L^2(E_1,\mu_1)}=1,
\qquad h>0.
$$

\begin{figure}[htbp]
  \centering
  \begin{subfigure}{0.45\textwidth}
    \centering
    \includegraphics[width=\linewidth]{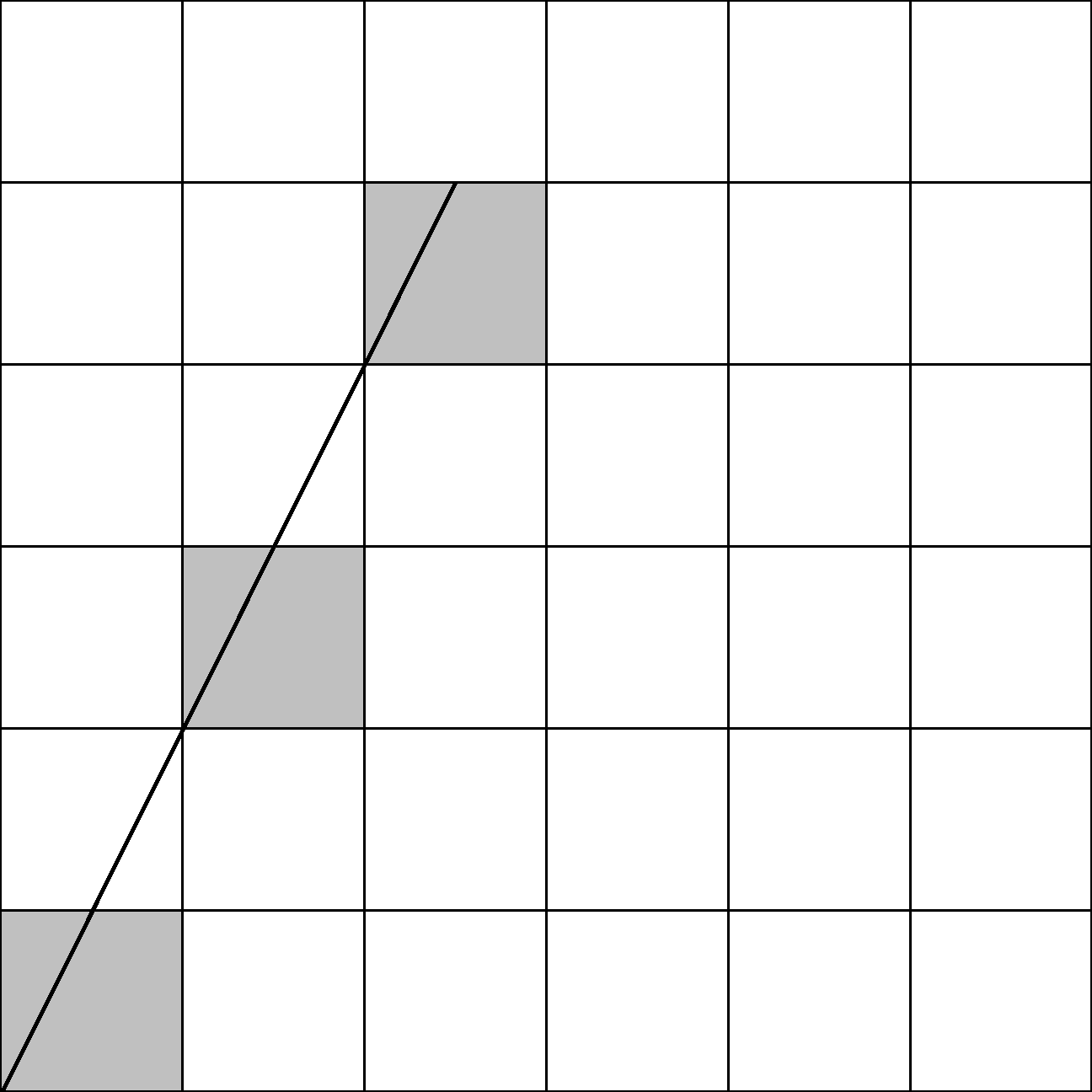}
    \caption{$E_1$}
    \label{fig:sub-a2}
  \end{subfigure}
  \hspace{2em}
  \begin{subfigure}{0.45\textwidth}
    \centering
    \includegraphics[width=\linewidth]{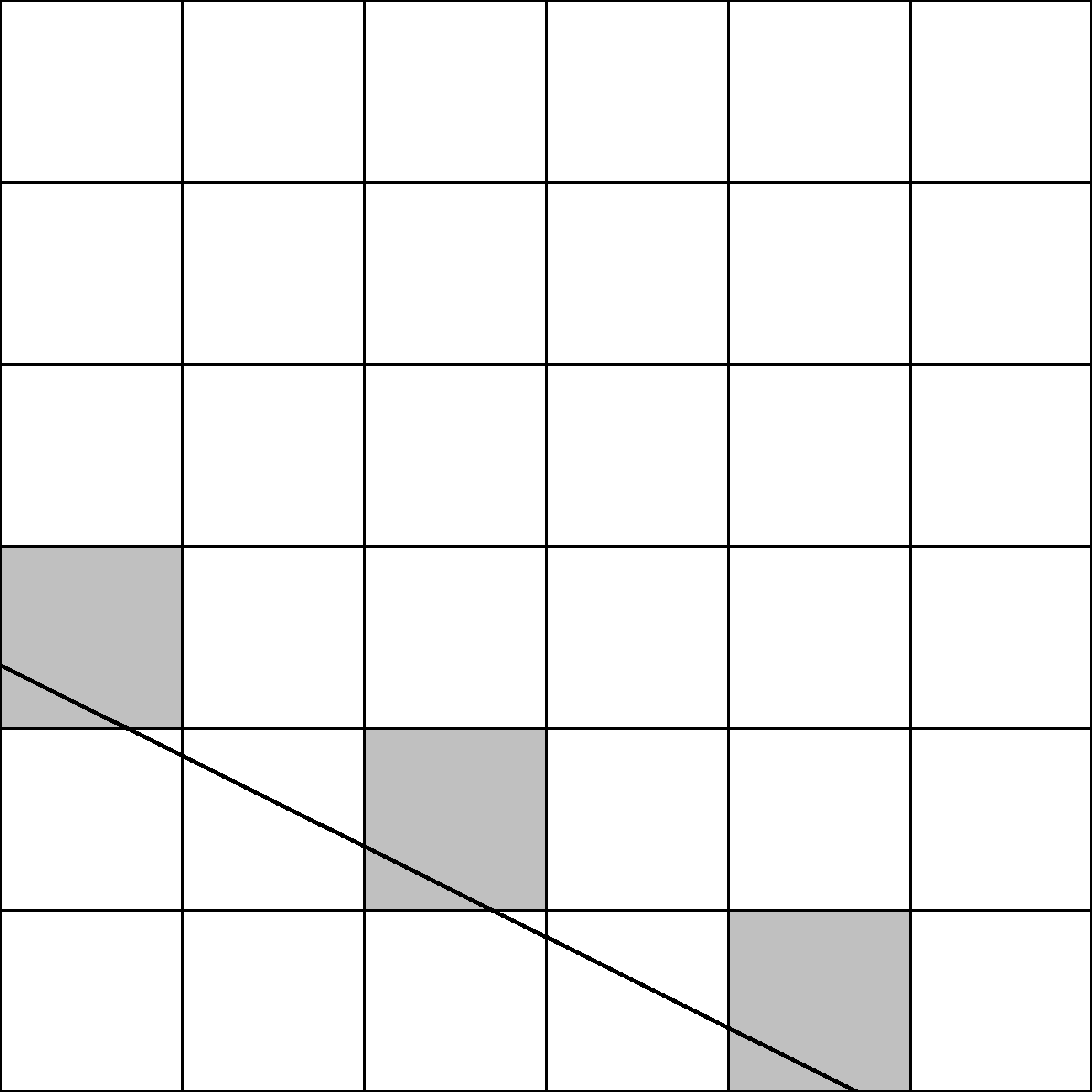}
    \caption{$E_2$}
    \label{fig:sub-b2}
  \end{subfigure}
  \caption{ The fractal squares $E_1$ and $E_2$ given by \eqref{def_D1D2} are contained in two   perpendicular lines.}    \label{fig:group2}
\end{figure}
\end{exmp}

This paper is organized as follows. In Section~\ref{sec 3}, we collect preliminary lemmas used in the proofs. In Section~\ref{sec 4}, we  state and prove the key inductive lemma, which is the main technical input for the later arguments. In Section~\ref{sec 5}, we prove the main theorems. 

\section{Preliminaries}\label{sec 3}

In this section, we introduce the functional spaces and several
technical lemmas used in the proof.

Let $C^1(I)$ denote the space of functions on $I$ whose partial
derivatives of order one exist and are continuous, and let
$C^\infty(I)$ denote the space of functions on $I$ whose partial
derivatives of all orders exist.  For $\theta>0$ and
$f\in C^1(I)$, write
$$
\|f\|_{\mathcal{C}_\theta(I)}
=\max\bigl\{\sup_I|f|,\ \theta\,l(I)\cdot\sup_I|\nabla f|\bigr\}.
$$
Let $C_\theta(I)$ denote $C^1(I)$ equipped with this norm.

\begin{lem}\label{lem:expdecay}
Given a square $I \subset \R^2$,  let $I'\subset I$ be a square
with $l(I')\le\tfrac14 l(I)$. Suppose $\psi\in C^\infty(I)$ and $\theta>0$
satisfy
\begin{equation}\label{assumeI}
4\theta\, l(I')\cdot \sup_{I'}|\nabla \psi|\le 1.
\end{equation}
Then for every $f\in C_\theta(I)$,
\begin{equation}\label{fCthetaI}
\theta\, l(I')\cdot\sup_{I'}\bigl|\nabla(\exp(i\psi)f)\bigr|
\le \tfrac12\,\|f\|_{\mathcal{C}_\theta(I)},
\end{equation}
and consequently
$$
\|\exp(i\psi)f\|_{\mathcal{C}_\theta(I')}
\le \|f\|_{\mathcal{C}_\theta(I)}.
$$
\end{lem}
\begin{proof}
Since $\nabla\bigl(\exp(i\psi)f\bigr)=\exp(i\psi)\bigl(\nabla f+if\,\nabla\psi\bigr)
$,  we have
$$
\bigl|\nabla\bigl(\exp(i\psi)f\bigr)\bigr|
\le |\nabla f|+|f|\,|\nabla\psi|.
$$
It follows that
$$
\theta l(I')\sup_{I'}\bigl|\nabla\bigl(\exp(i\psi)f\bigr)\bigr|
\le \theta l(I')\sup_{I'}\bigl(|f|\,|\nabla\psi|\bigr)
+\theta l(I')\sup_{I'}|\nabla f|.
$$
For the first term, since $|f|\le\|f\|_{\mathcal{C}_\theta(I)}$, by \eqref{assumeI}, we have
$$
\theta l(I')\sup_{I'}\bigl(|f|\,|\nabla\psi|\bigr)
\le \theta l(I')\,\|f\|_{\mathcal{C}_\theta(I)}\sup_{I'}|\nabla\psi|
\le \tfrac14\|f\|_{\mathcal{C}_\theta(I)}.
$$
For the second term, since
$\theta l(I)\sup_I|\nabla f|\le\|f\|_{\mathcal{C}_\theta(I)}$ and
$l(I')\le\tfrac14 l(I)$, we obtain
$$
\theta l(I')\sup_{I'}|\nabla f|
\le \frac{l(I')}{l(I)}\cdot\theta l(I)\sup_I|\nabla f|
\le \tfrac14\|f\|_{\mathcal{C}_\theta(I)}.
$$
Combining them together, \eqref{fCthetaI} follows.

Finally, since
$$
\sup_{I'}|\exp(i\psi)f|=\sup_{I'}|f|\le\sup_I|f|\le\|f\|_{\mathcal{C}_\theta(I)},
$$
by  \eqref{fCthetaI},  it follows that
$$
\|\exp(i\psi)f\|_{\mathcal{C}_\theta(I')}
=\max\bigl\{\sup_{I'}|f|,\ \theta l(I')\sup_{I'}\bigl|\nabla(\exp(i\psi)f)\bigr|\bigr\}
\le \|f\|_{\mathcal{C}_\theta(I)}.  \qedhere
$$
\end{proof}

The following lemma is a direct consequence of the mean value inequality.
\begin{lem}\label{lem:meanvalue}
Let $f\in C_\theta(I)$. Then for all $x,x'\in I$,  we have
$$
|f(x)-f(x')| \leq \frac{|x-x'|}{\theta l(I)}\cdot \|f\|_{\mathcal{C}_\theta(I)}.
$$
\end{lem}

The following elementary lemma is used repeatedly in our proofs.
\begin{lem}\label{lem:convex}
Let $\mathcal H$ be a Hilbert space, let $(p_1,\dots,p_n)$ be a
probability vector with $p_j>0$ for all $j$, and let
$f_1,\dots,f_n\in\mathcal H$. Then
\begin{equation}\label{sumpjfj}
\Big\|\sum_{j=1}^n p_j f_j\Big\|_{\mathcal H}^2
=\sum_{j=1}^n p_j\|f_j\|_{\mathcal H}^2
-\sum_{1\le j<\ell\le n}p_jp_\ell\|f_j-f_\ell\|_{\mathcal H}^2.
\end{equation}
Moreover, if there exist constants $\epsilon,R\ge 0$ such that
\begin{equation}\label{condition}
\sum_{j=1}^n p_j\|f_j\|_{\mathcal H}^2=R,\qquad
\Big\|\sum_{j=1}^n p_j f_j\Big\|_{\mathcal H}^2\ge(1-\epsilon)R,\qquad
\min_j p_j\ge 2\sqrt\epsilon,
\end{equation}
then for all $j$
\begin{equation}\label{fj}
\tfrac12\sqrt R\le\|f_j\|_{\mathcal H}\le\tfrac32\sqrt R.
\end{equation}
\end{lem}

\begin{proof}
The identity~\eqref{sumpjfj} follows by a direct computation.
To show~\eqref{fj}, note that by~\eqref{sumpjfj} and~\eqref{condition},
$$
\sum_{1\le j<\ell\le n}p_jp_\ell\|f_j-f_\ell\|_{\mathcal H}^2
=R-\Big\|\sum_{j=1}^n p_j f_j\Big\|_{\mathcal H}^2
\le\epsilon R.
$$
This implies that for every pair $j,\ell$,
$$
p_jp_\ell\|f_j-f_\ell\|_{\mathcal H}^2\le\epsilon R.
$$
Since $p_1,\dots,p_n>0$, by ~\eqref{condition}, it follows that
$$
\|f_j-f_\ell\|_{\mathcal H}^2
\le\frac{\epsilon R}{(\min_j p_j)^2}\le\frac14 R,
$$
hence $\|f_j-f_\ell\|_{\mathcal H}\le\tfrac12\sqrt R$ for all $j,\ell$. This implies that
$$
\max_j\|f_j\|_{\mathcal H}-\min_j\|f_j\|_{\mathcal H}\le\tfrac12\sqrt R.
$$

On the other hand, since
$\sum_j p_j\|f_j\|^2=R$ and $\sum_j p_j=1$, it is obvious that
$$
\min_j\|f_j\|_{\mathcal H}\le\sqrt R\le \max_j\|f_j\|_{\mathcal H}.
$$
We immediately obtain that
$$
\max_j\|f_j\|_{\mathcal H}\le \min_j\|f_j\|_{\mathcal H}+\tfrac12\sqrt R\le\tfrac32\sqrt R,
\qquad
\min_j\|f_j\|_{\mathcal H}\ge\max_j\|f_j\|_{\mathcal H}-\tfrac12\sqrt R\ge\tfrac12\sqrt R,
$$
and this gives ~\eqref{fj}.
\end{proof}

\section{The inductive lemma}\label{sec 4}
Recall that $E_i(\lambda)=E(N,\lambda\mathcal{D}_i)$, and $\mu_i^\lambda$
is the uniform self-similar measure on $E_i(\lambda)$. Let
$\{\phi_u\}_{u=1}^{n_1}$ and $\{\psi_v\}_{v=1}^{n_2}$ be defined by
$$
\phi_u(x)=\frac{1}{N}(x+\lambda d_u),\qquad d_u\in\mathcal{D}_1,
$$
and
$$
\psi_v(x)=\frac{1}{N}(x+\lambda d'_v),\qquad d'_v\in\mathcal{D}_2.
$$
Then $E_1(\lambda)$ and $E_2(\lambda)$ are the attractors of
$\{\phi_u\}_{u=1}^{n_1}$ and $\{\psi_v\}_{v=1}^{n_2}$, respectively.

For each $k\ge 1$, set
$$
\Sigma_1^k=\{u_1\cdots u_k:1\le u_i\le n_1\},\qquad
\Sigma_1^*=\bigcup_{k=1}^\infty\Sigma_1^k,
$$
and let
$$
\Sigma_1^\infty=\{u_1u_2\cdots:1\le u_i\le n_1\}
$$
be the set of infinite words over $\{1,\dots,n_1\}$. We define  $\Sigma_2^k,\Sigma_2^*$ and
$\Sigma_2^\infty$ analogously with $n_2$ in place of
$n_1$. For $\bu=u_1\cdots u_k\in\Sigma_1^k$ and $\bv=v_1\cdots v_l\in\Sigma_2^l$,
write $\bu^-=u_1\cdots u_{k-1}$ and $\bv^-=v_1\cdots v_{l-1}$, interpreted as the empty word $\varnothing$ when $k=1$ or $l=1$. Set
$$
I_\bu=\phi_{u_1}\circ\cdots\circ\phi_{u_k}([0,\lambda]^2),
\qquad
J_\bv=\psi_{v_1}\circ\cdots\circ\psi_{v_l}([0,\lambda]^2),
$$
with the convention $I_{\varnothing}=J_{\varnothing}=[0,\lambda]^2$.
For each $k\ge 1$, define the cut sets
$$\Sigma_1(k)=\{\bu \in \Sigma_1^* : l(I_\bu) \leq M^{-k} < l(I_{\bu^-})\},$$
$$\Sigma_2(k)=\{\bv \in \Sigma_2^* : l(J_\bv) \leq M^{-k} < l(J_{\bv^-})\}.$$

Let
$$
V_1(k)=\{I_\bu:\bu\in\Sigma_1(k)\},\qquad
V_2(k)=\{J_\bv:\bv\in\Sigma_2(k)\}.
$$
For $i=1,2$, set $V_i=\bigcup_{k=1}^\infty V_i(k)$. For $I\in V_i(k)$, we say
$I'\in V_i(k+1)$ is a child of $I$ if $I'\subset I$. If $I\in V_i(k)$,
then
$$
N^{-1}M^{-k}<l(I)\le M^{-k}.
$$
For each \(\bu\in \Sigma_i(k)\), since \(l(I_\bu)=\lambda N^{-|\bu|}\) and \(M=N^\kappa\),  we have
\[
\kappa k+\log_N\lambda\le |\bu|<\kappa k+1+\log_N\lambda.
\]
Hence every word in \(\Sigma_i(k)\) has the same length, namely
\[
s_k=\kappa k+\lceil\log_N\lambda\rceil.
\]
  In particular, \(s_{k+1}-s_k=\kappa\). Hence each element of $V_i(k)$ has exactly
$n_i^\kappa$ children in $V_i(k+1)$.

Since $\mu_i^\lambda$ is the uniform self-similar measure with weight $n_i^{-1}$, for every $m\ge1$,
$$
\mu_1^\lambda(I_{\bu})=n_1^{-m}\quad(\bu\in\Sigma_1^m),
\qquad
\mu_2^\lambda(J_{\bv})=n_2^{-m}\quad(\bv\in\Sigma_2^m).
$$
In particular, if $I\in V_1(k)$, then $I=I_{\bu}$ for some
$\bu\in\Sigma_1(k)$, whose length is $s_k$, and
$$
\mu_1^\lambda(I)=n_1^{-s_k};
$$
similarly,
$$
\mu_2^\lambda(J)=n_2^{-s_k}\qquad(J\in V_2(k)).
$$
Thus we obtain that
$$
\frac{\mu_i^\lambda(I')}{\mu_i^\lambda(I)}=n_i^{-\kappa}=\frac1{m_i},
$$
and $V_i(k)$ partitions $E_i(\lambda)$ up to $\mu_i^\lambda$-null sets.

Let $m_1=n_1^\kappa$, $m_2=n_2^\kappa$, with $\kappa$ chosen above.
Then $m_i=M^{\delta_i}$. Moreover, the constant $\varepsilon_1$ in
Theorem~\ref{thm:lambdaD} satisfies
$$
0<\varepsilon_1\le(96M^{2(\delta_1+\delta_2)})^{-1}.
$$

Fix an integer $K\ge 2$, and set $h=M^{-K}$. Fix
$f\in L^2(E_2(\lambda),\mu_2^\lambda)$. For each $J\in V_2$, let $y_J$ denote the
centre of $J$, and define
\begin{equation}\label{def_FJx}
F_J(x)=\frac{1}{\mu_2^\lambda(J)}
\int_J \exp\left(\frac{i\langle x,y\rangle-i\langle x,y_J\rangle}{h}\right)
f(y)\,d\mu_2^\lambda(y).
\end{equation}
Equivalently,
$$
F_J(x)=\frac{1}{\mu_2^\lambda(J)}
\exp\left(-\frac{i\langle x,y_J\rangle}{h}\right)
\mathcal{B}_h(\mathds{1}_J f)(x).
$$
Since $f\in L^1(\mu_2^\lambda)$, the function $F_J$ is smooth on
$\mathbb R^2$.

For the remainder of the paper, we take
\begin{equation*} 
\theta = \frac{1}{8}.
\end{equation*}
For $J\in V_2(k)$, with $1\le k\le K-1$, define the piecewise
constant function
\begin{equation}\label{defEJ}
G_J(x)=\sum_{I \in V_1(K - k)}
\|F_J\|_{\mathcal{C}_{\frac{1}{8}}(I)} \cdot \mathds{1}_I(x).
\end{equation}
Since $V_1(K-k)$ partitions $E_1(\lambda)$ up to $\mu_1^\lambda$-null sets and
$$
\|F_J\|_{\mathcal{C}_{\frac{1}{8}}(I)}
=\max\Bigl\{\sup_I|F_J|,\;
\theta\,l(I)\sup_I|\nabla F_J|\Bigr\}
\ge \sup_I|F_J|,
$$
we have
$$
|F_J(x)|\le G_J(x)
$$
for $\mu_1^\lambda$-almost every $x\in E_1(\lambda)$. All identities between
piecewise constant functions below are understood
$\mu_1^\lambda$-almost everywhere.

Let $J\in V_2(k)$ with $1\le k<K-1$, and let
$J_1,\dots,J_{m_2}\in V_2(k+1)$ be the children of $J$. Then
$\mu_2^\lambda(J_b)=\mu_2^\lambda(J)/m_2$ for every $b$, and the
functions $F_J$ and $F_{J_b}$ given by \eqref{def_FJx} are related pointwise on
$\mathbb R^2$ by
 \begin{equation}\label{FJpsib}
F_J(x)=\frac1{m_2}\sum_{b=1}^{m_2}\exp(i\Psi_b(x))F_{J_b}(x),
\qquad
\Psi_b(x)=\frac{\langle x,y_{J_b}\rangle-\langle x,y_J\rangle}{h}.
\end{equation}
\begin{lem}\label{induct}
If $E_1$ and $E_2$ are nonorthogonal, then
$$
\|G_J\|_{L^2 (E_1(\lambda),\mu_1^\lambda)}^2 \leq (1-\varepsilon_1)\sum_{b=1}^{m_2} \frac{\mu_2^\lambda(J_b)}{\mu_2^\lambda(J)} \|G_{J_b}\|_{L^2 (E_1(\lambda),\mu_1^\lambda)}^2.
$$
\end{lem}

\begin{proof}
Fix $I \in V_1(K-1-k)$ and let $I_1,\dots,I_{m_1}$ be the children of $I$. It is clear that
$$
\frac{\mu_1^\lambda(I_a)}{\mu_1^\lambda(I)} = \frac{1}{m_1}, \qquad \frac{\mu_2^\lambda(J_b)}{\mu_2^\lambda(J)} = \frac{1}{m_2}.
$$
Hence it suffices to show that for all $I \in V_1(K-1-k)$,  we have
$$
\| G_J \|_{L^2(I,\mu_1^\lambda)}^2 \leq (1 - \varepsilon_1) \frac{1}{m_2} \sum_{b=1}^{m_2} \| G_{J_b} \|_{L^2(I,\mu_1^\lambda)}^2.
$$

We prove the inequality by contradiction. Suppose that it
fails for some $I^*\in V_1(K-1-k)$, and let
$I^*_1,\dots,I^*_{m_1}\in V_1(K-k)$ be the children of $I^*$.
Write
\begin{equation}\label{defR}
R=\frac{1}{m_2} \sum_{b=1}^{m_2} \|F_{J_b}\|_{\mathcal C_{\frac{1}{8}}(I^*)}^2.
\end{equation}
By the definition of $G_J$ and the fact that
$\mu_1^\lambda(I^*_a)=\mu_1^\lambda(I^*)/m_1$, the failure of the inequality is equivalent to
\begin{equation}\label{failure}
\frac{1}{m_1}
\sum_{a=1}^{m_1}
\|F_J\|_{\mathcal C_{\frac{1}{8}}(I^*_a)}^2
>(1-\varepsilon_1)R.
\end{equation}
First note that $R>0$. Indeed, if $R=0$, then
$\|F_{J_b}\|_{\mathcal C_{\frac{1}{8}}(I^*)}=0$ for every $b$, hence
$F_{J_b}=0$ on $I^*$. By \eqref{FJpsib}, $F_J=0$ on $I^*$,
and since $I^*_a\subset I^*$, the left-hand side of \eqref{failure} is $0$, contradicting \eqref{failure}. Thus  $R>0$.

We derive a contradiction to \eqref{failure} through the following claims.

 \begin{clm}\label{lem:noimprove}
Let $J\in V_2(k)$ with $1\le k<K-1$, and let
$J_1,\dots,J_{m_2}\in V_2(k+1)$ be its children. Then
\begin{equation}\label{EJL2}
\|G_J\|_{L^2(I^*,\mu_1^\lambda)}^2
\le \frac{1}{m_2}
\sum_{b=1}^{m_2}
\|G_{J_b}\|_{L^2(I^*,\mu_1^\lambda)}^2 .
\end{equation}
\end{clm}
 \begin{proof}
Let $I^*_1,\dots,I^*_{m_1}\in V_1(K-k)$ be the children of
$I^*$. Since $l(I^*_a)l(J)\le M^{-(K-k)}M^{-k}=h$ and $\theta =\frac{1}{8}$, for all \(a=1,\dots,m_1\) and \(b=1,\dots,m_2\),
\begin{equation}\label{thetaIa}
4\theta\, l(I^*_a)\sup_{I^*_a}|\nabla\Psi_b|
\le \frac{8\theta\, l(I^*_a)l(J)}{h}
\le 1.
\end{equation}
Since $I^*_a$ is a child of $I^*$,  $l(I^*_a)\le \frac14\,l(I^*)$. Applying Lemma~\ref{lem:expdecay} with $I'=I^*_a$, we obtain
$$
\|\exp(i\Psi_b)F_{J_b}\|_{\mathcal C_{\frac{1}{8}}(I^*_a)}
\le \|F_{J_b}\|_{\mathcal C_{\frac{1}{8}}(I^*)}.
$$
By \eqref{FJpsib},
\begin{equation}\label{FJCthetaIa}
\begin{aligned}
\|F_J\|_{\mathcal C_{\frac{1}{8}}(I^*_a)}^2
&\le
\Bigl(\frac1{m_2}\sum_{b=1}^{m_2}
\|F_{J_b}\|_{\mathcal C_{\frac{1}{8}}(I^*)}\Bigr)^2 \le
\frac1{m_2}\sum_{b=1}^{m_2}
\|F_{J_b}\|_{\mathcal C_{\frac{1}{8}}(I^*)}^2 .
\end{aligned}
\end{equation}
By \eqref{defEJ},
\begin{equation}\label{EJIa}
G_J|_{I^*_a}
=\|F_J\|_{\mathcal C_{\frac{1}{8}}(I^*_a)},
\qquad
G_{J_b}|_{I^*}
=\|F_{J_b}\|_{\mathcal C_{\frac{1}{8}}(I^*)}.
\end{equation}
Multiplying \eqref{FJCthetaIa} by $\mu_1^\lambda(I^*_a)$ and summing
over $a$ with $\sum_{a=1}^{m_1}\mu_1^\lambda(I^*_a) =\mu_1^\lambda(I^*),$
we obtain \eqref{EJL2}.
\end{proof}

\begin{clm}\label{lem:upper}
There exist \(x_a\in I^*_a\), \(a=1,\dots,m_1\), such that
\begin{equation}\label{sumFJxa}
\frac{1}{m_1}\sum_{a=1}^{m_1}|F_J(x_a)|^2>(1-2\varepsilon_1)R.
\end{equation}
\end{clm}
\begin{proof}
By Lemma~\ref{lem:expdecay} and \eqref{thetaIa}, we have
$$
\theta\, l(I^*_a)\sup_{I^*_a}
\bigl|\nabla(\exp(i\Psi_b)F_{J_b})\bigr|
\le \frac12 \|F_{J_b}\|_{\mathcal C_{\frac{1}{8}}(I^*)} .
$$
It follows by \eqref{FJpsib} and the triangle inequality that for all
$a$,
\begin{equation}\label{FJCthetaIa2}
\|F_J\|_{\mathcal C_{\frac{1}{8}}(I^*_a)}
\le
\max\Bigl\{
\sup_{I^*_a}|F_J|,\;
\frac{1}{2m_2}
\sum_{b=1}^{m_2}
\|F_{J_b}\|_{\mathcal C_{\frac{1}{8}}(I^*)}
\Bigr\}.
\end{equation}
By \eqref{FJCthetaIa} we have
\begin{equation}\label{supIa}
\sup_{I^*_a}|F_J|^2
\le \|F_J\|_{\mathcal C_{\frac{1}{8}}(I^*_a)}^2
\le R .
\end{equation}

Set
$$
S_a=\sup_{I^*_a}|F_J|,
\qquad
T=\frac{1}{2m_2}
\sum_{b=1}^{m_2}
\|F_{J_b}\|_{\mathcal C_{\frac{1}{8}}(I^*)}.
$$
By the Cauchy--Schwarz inequality,
$$
T^2
\le \frac14\cdot\frac1{m_2}
\sum_{b=1}^{m_2}
\|F_{J_b}\|_{\mathcal C_{\frac{1}{8}}(I^*)}^2
=\frac R4 .
$$
From \eqref{FJCthetaIa2},
$\|F_J\|_{\mathcal C_{\frac{1}{8}}(I^*_a)}\le\max\{S_a,T\}$.
If the maximum equals $S_a$, then by \eqref{supIa},
$$
\|F_J\|_{\mathcal C_{\frac{1}{8}}(I^*_a)}^2
\le S_a^2
\le \frac12(R+S_a^2),
$$
 If the maximum equals $T$, then
 \begin{equation}\label{blocksup}
\|F_J\|_{\mathcal C_{\frac{1}{8}}(I^*_a)}^2 \le T^2
\le \frac{R}{4}
\le \frac{1}{2} (R+S_a^2),
\end{equation}
for all $a=1,\dots,m_1.$

Since $F_J$ is smooth on $\mathbb R^2$ and $I^*_a$ is compact, for each
$a$, we  choose $x_a\in I^*_a$ such that
$$
|F_J(x_a)|=S_a=\sup_{I^*_a}|F_J| .
$$
By \eqref{blocksup} and \eqref{failure}, we get
$$
(1-\varepsilon_1)R
<\frac1{m_1}\sum_{a=1}^{m_1}
\|F_J\|_{\mathcal C_{\frac{1}{8}}(I^*_a)}^2
\le\frac12R+\frac1{2m_1}\sum_{a=1}^{m_1}S_a^2 ,
$$
and hence
$$
\frac1{m_1}\sum_{a=1}^{m_1}S_a^2>(1-2\varepsilon_1)R .
$$
Since $S_a=|F_J(x_a)|$,   \eqref{sumFJxa} holds.
\end{proof}

Choose $x_a$ as in Claim~\ref{lem:upper}, and let
$$
F_{ab}=F_{J_b}(x_a)\in\mathbb C,\qquad
\omega_{ab}=\Psi_b(x_a)\in\mathbb R.
$$
By \eqref{FJpsib},
$$
F_J(x_a)=\frac1{m_2}\sum_{b=1}^{m_2}\exp(i\omega_{ab})F_{ab}.
$$
Applying \eqref{sumpjfj} with $p_b=\frac{1}{m_2}$ and
$f_b=\exp(i\omega_{ab})F_{ab}$, and using \eqref{sumFJxa}, we obtain
\begin{equation}\label{sumabFab}
\frac1{m_1m_2}\sum_{a,b}|F_{ab}|^2
>
(1-2\varepsilon_1)R
+
\frac1{m_1m_2^2}
\sum_{\substack{a,b,b'\\ b<b'}}
\bigl|
\exp(i(\omega_{ab}-\omega_{ab'}))F_{ab}-F_{ab'}
\bigr|^2.
\end{equation}
By \eqref{defR}, for every $a$,
\begin{equation}\label{sumbFab}
\frac1{m_2}\sum_{b=1}^{m_2}|F_{ab}|^2\le R.
\end{equation}
Hence the left-hand side of \eqref{sumabFab} is at most $R$. Therefore,
for all $a,b,b'$,
\begin{equation}\label{sumiwab}
\bigl|
\exp(i(\omega_{ab}-\omega_{ab'}))F_{ab}-F_{ab'}
\bigr|
<
\sqrt{2\varepsilon_1 R\,m_1m_2^2}
\le
2M^{\delta_1+\delta_2}\sqrt{\varepsilon_1 R}.
\end{equation}

\begin{clm} \label{lem:lowermag}
For all $a=1,\dots,m_1,\ b=1,\dots,m_2$,   we have
\begin{equation}\label{Fab}
|F_{ab}| \geq \frac{1}{2} \sqrt{R}.
\end{equation}
\end{clm}
\begin{proof}
For each $a=1,\dots,m_1,$ set
$$
A_a=\frac1{m_2}\sum_{b=1}^{m_2}|F_{ab}|^2.
$$
By \eqref{sumabFab} and \eqref{sumbFab},
$$
\frac1{m_1}\sum_{a=1}^{m_1}(R-A_a)<2\varepsilon_1 R.
$$
For each $a$,
$$
\frac{1}{m_1}(R-A_a)\le \frac{1}{m_1}\sum_{a'=1}^{m_1}(R-A_{a'})
<2\varepsilon_1 R,
$$
and it implies that $R-A_a<2\varepsilon_1 m_1R<\frac{R}{2}$ since  $\frac{1}{m_1}>4\varepsilon_1$. Thus
$$
\frac{1}{m_2}\sum_{b=1}^{m_2}|F_{ab}|^2=A_a>\frac{R}{2}.
$$

Similarly to the proof of Lemma~\ref{lem:convex}, fix $a$.  Since $A_a>R/2$, we have $\max_b |F_{ab}|\ge \sqrt{R/2}$.  On the other hand the difference $\max_b |F_{ab}| - \min_b |F_{ab}|$ is bounded above by ~\eqref{sumiwab}. We then have

$$
\min_b |F_{ab}| \geq \sqrt{ \tfrac{1}{2} R } - 2  M^{\delta_1+\delta_2} \sqrt{\varepsilon_1 R} \geq \tfrac{1}{2} \sqrt{R}.
$$

\end{proof}

\begin{clm}\label{lem:upperbound}
For every $b=1,\dots,m_2$,
$$
\|F_{J_b}\|_{\mathcal C_{\frac{1}{8}}(I^*)}\le \frac{3}{2}\sqrt R.
$$
\end{clm}
\begin{proof}
By \eqref{FJCthetaIa}, we have
$$
\|F_J\|_{\mathcal C_{\frac{1}{8}}(I^*_a)}^2
\le
\Bigl(\frac1{m_2}\sum_{b=1}^{m_2}
\|F_{J_b}\|_{\mathcal C_{\frac{1}{8}}(I^*)}\Bigr)^2 .
$$
Summing over $a$ with weights $\frac{1}{m_1}$ and using \eqref{failure},
$$
\Bigl(\frac1{m_2}\sum_{b=1}^{m_2}
\|F_{J_b}\|_{\mathcal C_{\frac{1}{8}}(I^*)}\Bigr)^2
\ge
\frac1{m_1}\sum_{a=1}^{m_1}
\|F_J\|_{\mathcal C_{\frac{1}{8}}(I^*_a)}^2
>
(1-\varepsilon_1)R .
$$
Since $\frac{1}{m_2}\ge 2\sqrt{\varepsilon_1}$, by \eqref{defR} and Lemma~\ref{lem:convex}, it follows that
$$
\|F_{J_b}\|_{\mathcal C_{\frac{1}{8}}(I^*)}\le \tfrac32\sqrt R.
$$
\end{proof}

\begin{clm}\label{lem:discrepancy}
Let $a,a'=1,\dots,m_1$ and $b=1,\dots,m_2$. Then
$$
|F_{ab}-F_{a'b}|
\le
\frac{3\sqrt R\,|x_a-x_{a'}|}{2\theta l(I^*)}
\le
12\sqrt R\,N M^{K-1-k}|x_a-x_{a'}|.
$$
\end{clm}

\begin{proof}
Applying Lemma~\ref{lem:meanvalue} on $I^*$ to the function
$F_{J_b}\in C_{\frac{1}{8}}(I^*)$, we get
$$
|F_{ab}-F_{a'b}|
=
|F_{J_b}(x_a)-F_{J_b}(x_{a'})|
\le
\frac{|x_a-x_{a'}|}{\theta l(I^*)}
\|F_{J_b}\|_{\mathcal C_{\frac{1}{8}}(I^*)}.
$$
By Claim~\ref{lem:upperbound},
$\|F_{J_b}\|_{\mathcal C_{\frac{1}{8}}(I^*)}\le \frac{3}{2}\sqrt R$, and hence
$$
|F_{ab}-F_{a'b}|
\le
\frac{3\sqrt R\,|x_a-x_{a'}|}{2\theta l(I^*)}.
$$
Since $I^*\in V_1(K-1-k)$, we have $l(I^*)>N^{-1}M^{-(K-1-k)}.$
Recall that  $\theta=\frac{1}{8}$, and this implies $\theta\,l(I^*)>\frac{1}{8}N^{-1}M^{-(K-1-k)}.$ It follows that
$$
|F_{ab}-F_{a'b}| \le
12\sqrt R\,N M^{K-1-k}\,|x_a-x_{a'}|.
$$
\end{proof}

Fix $d,d'\in\mathcal D_1$ and $e,e'\in\mathcal D_2$ with
$\langle d-d',e-e'\rangle\ne0$, and let
$$
v=d-d',\qquad w=e-e'.
$$
Since the digits are  integer vectors, it is clear that  $|\langle v,w\rangle|\ge1$.

Choose $a,a'$ such that the words corresponding to
$I^*_a,I^*_{a'}\in V_1(K-k)$ agree at every position except
the $(s_{K-1-k}+2q)$-th, where they have digits $d,d'$.
Similarly choose $b,b'$ such that the children
$J_b,J_{b'}\in V_2(k+1)$ of $J$ have appended digits $e,e'$
at the $(s_k+2q)$-th position and identical digits elsewhere.
Their centres differ by $M^{-\frac{2}{3}}l(I^*)v$ and $M^{-\frac{2}{3}}l(J)w,$
respectively. Recall that \(x_a\) is the point chosen in Claim~\ref{lem:upper},
and \(y_b=y_{J_b}\) denotes the centre of \(J_b\). Consequently,
$$
x_a-x_{a'}=l(I^*)(M^{-\frac{2}{3}}v+\xi),
\qquad |\xi|\le \frac{\sqrt2}{M},
\qquad
y_b-y_{b'}=M^{-\frac{2}{3}}l(J)w.
$$

Since $|v|,|w|\le\sqrt2(N-1)$ and $|\langle\xi,w\rangle|\le 2(N-1)M^{-1}
<\frac12 M^{-\frac{2}{3}},$  it follows that
$$
\frac12 l(I^*)l(J)M^{-\frac{4}{3}}
\le
|\langle x_a-x_{a'},y_b-y_{b'}\rangle|
\le
2N^2 l(I^*)l(J)M^{-\frac{4}{3}},
$$
and
$$
|x_a-x_{a'}|\le 2N l(I^*)M^{-\frac{2}{3}}.
$$
Set
$$
\tau =\omega_{ab}+\omega_{a'b'}-\omega_{a'b}-\omega_{ab'}
=\frac{\langle x_a-x_{a'},y_b-y_{b'}\rangle}{h}.
$$
The cut-set bounds give
$$
N^{-2}M<\frac{l(I^*)l(J)}{h}\le M.
$$
Hence
$$
\frac1{2N^2}M^{-\frac{1}{3}}
\le |\tau|
\le 2N^2M^{-\frac{1}{3}}<\pi.
$$

\begin{clm}\label{lem:exp}
Assume that $\tau\in\mathbb{R}$ and $|\tau|\leq \pi$. Then $|e^{i\tau}-1|\geq \frac{2}{\pi}|\tau|$.
\end{clm}

Therefore, by Claim~\ref{lem:exp},  the phase factor $e^{i\tau}$ is bounded away from 1, which combined with ~\eqref{Fab} gives a lower bound on the discrepancy:
\begin{equation}\label{Fabeitau}
|F_{ab}| \cdot |e^{i\tau} - 1| \geq \frac{|\tau|\sqrt{R}}{\pi} \geq  \frac{1}{2\pi N^2} M^{-\frac{1}{3}} \sqrt{R}.
\end{equation}

On the other hand, we estimate the same quantity from above.
Set
$$
\varepsilon_{\mathrm{ph}}=2M^{\delta_1+\delta_2}\sqrt{\varepsilon_1 R},
\qquad
\eta=32N M^{-\frac{2}{3}}\sqrt{R}.
$$
For these selected children,  since $|x_a-x_{a'}|\le 2Nl(I^*)M^{-\frac{2}{3}}$, by Claim~\ref{lem:discrepancy}, we have  $|F_{ac}-F_{a'c}|\le \eta$ for every $c$.  By the definition of $\tau$, we obtain
\begin{equation}\label{Fabeitau-upper}
\begin{aligned}
|F_{ab}|\,|e^{i\tau}-1| &=|e^{i\tau}F_{ab}-F_{ab}|\\
&\leq
\left| e^{i(\omega_{a'b'}-\omega_{a'b})}
\left(e^{i(\omega_{ab}-\omega_{ab'})}F_{ab}-F_{ab'}\right)\right| \\
&\quad
+\left| e^{i(\omega_{a'b'}-\omega_{a'b})}F_{ab'}
-e^{i(\omega_{a'b'}-\omega_{a'b})}F_{a'b'}\right| \\
&\quad
+\left| e^{i(\omega_{a'b'}-\omega_{a'b})}F_{a'b'}-F_{a'b}\right| \\
&\quad
+|F_{a'b}-F_{ab}|.
\end{aligned}
\end{equation}
By~\eqref{sumiwab} and  Claim~\ref{lem:discrepancy}, it follows that
$$
|F_{ab}|\,|e^{i\tau}-1|
\leq 2\varepsilon_{\mathrm{ph}} + 2\eta
=
4M^{\delta_1+\delta_2}\sqrt{\varepsilon_1 R}
+
64N M^{-\frac{2}{3}}\sqrt{R}.
$$
Combining this  with \eqref{Fabeitau}, we get
$$
\frac{1}{2\pi N^2}M^{-\frac{1}{3}}
\le
4M^{\delta_1+\delta_2}\sqrt{\varepsilon_1}
+
64NM^{-\frac{2}{3}}.
$$
However, by the definition of $\varepsilon_1$ and
$M^{\frac{1}{3}}=N^q>256\pi N^3$, we have
$$
4M^{\delta_1+\delta_2}\sqrt{\varepsilon_1}
=
\frac{1}{4\pi N^2}M^{-\frac{1}{3}},
\qquad
64NM^{-\frac{2}{3}}
<
\frac{1}{4\pi N^2}M^{-\frac{1}{3}}.
$$
This is a contradiction and proves Lemma~\ref{induct}.
\end{proof}

\section{Proofs of the Main results }\label{sec 5}
In this section, we prove our main conclusions. First, we use Lemma~\ref{induct} to prove Theorem~\ref{thm:lambdaD}.

\begin{proof}[Proof of Theorem~\ref{thm:lambdaD}]
For $K=1$, we have $h=M^{-1}$ and the trivial bound
$$
\|\mathcal B_h\|_{L^2(E_2(\lambda),\mu_2^\lambda)\to
L^2(E_1(\lambda),\mu_1^\lambda)}\le 1.
$$
Since
$$
C h^{\varepsilon_0}=(1-\varepsilon_1)^{-\frac{1}{2}}>1,
$$
we have
$$
\|\mathcal B_h\|_{L^2(E_2(\lambda),\mu_2^\lambda)\to
L^2(E_1(\lambda),\mu_1^\lambda)}
\le 1
< C h^{\varepsilon_0}.
$$
Thus   it suffices to prove the estimate  for $K\ge 2$.

 Fix $J\in V_2(K-1)$ and $I\in V_1(1)$. Since $y_J$ is the centre
of $J$, for every $y\in J$,
$$
\sup_{x\in I}\left|\nabla_x
\frac{i\langle x,y\rangle-i\langle x,y_J\rangle}{h}\right|
=
\frac{|y-y_J|}{h}
\le
\frac{l(J)}{h}
\le M.
$$
Since $l(I)\le M^{-1}$ and $\theta=\frac{1}{8}$,
$$
4\theta\,l(I)\sup_{x\in I}\left|\nabla_x
\frac{i\langle x,y\rangle-i\langle x,y_J\rangle}{h}\right|
\le
4\cdot\frac18\cdot M^{-1}\cdot M
=\frac12
\le 1.
$$
Moreover,
$$
\sup_I|F_J|
\le
\frac1{\mu_2^\lambda(J)}\int_J|f|\,d\mu_2^\lambda,
$$
and
$$
\sup_I|\nabla F_J|
\le
\frac{l(J)}{h}\,
\frac1{\mu_2^\lambda(J)}
\int_J|f|\,d\mu_2^\lambda,
$$
so
$$
\theta\,l(I)\sup_I|\nabla F_J|
\le
\frac18\cdot
\frac1{\mu_2^\lambda(J)}
\int_J|f|\,d\mu_2^\lambda.
$$
Consequently,
$$
G_J|_I=\|F_J\|_{\mathcal C_\theta(I)}
\le
\frac1{\mu_2^\lambda(J)}\int_J|f|\,d\mu_2^\lambda
\le
\frac{\|f\|_{L^2(J,\mu_2^\lambda)}}{\sqrt{\mu_2^\lambda(J)}}.
$$
Integrating over $E_1(\lambda)$ with respect to $\mu_1^\lambda$,
we obtain
\begin{equation}\label{base}
\|G_J\|_{L^2(E_1(\lambda),\mu_1^\lambda)}^2
\le
\frac{\|f\|_{L^2(J,\mu_2^\lambda)}^2}{\mu_2^\lambda(J)},
\qquad J\in V_2(K-1).
\end{equation}

By Lemma~\ref{induct}, if $J\in V_2(k)$ with $1\le k<K-1$,
and $J_1,\dots,J_{m_2}\in V_2(k+1)$ are its children, then
\begin{equation}\label{step}
\|G_J\|_{L^2(E_1(\lambda),\mu_1^\lambda)}^2
\le
(1-\varepsilon_1)
\sum_{b=1}^{m_2}
\frac{\mu_2^\lambda(J_b)}{\mu_2^\lambda(J)}
\|G_{J_b}\|_{L^2(E_1(\lambda),\mu_1^\lambda)}^2.
\end{equation}
Applying \eqref{step} recursively from level $K-1$ down to level
$k$, starting from \eqref{base} and using the additivity of
$\|f\|_{L^2(J,\mu_2^\lambda)}^2$ over the children of $J$, we
obtain for every $J\in V_2(k)$ with $1\le k\le K-1$,
\begin{equation}\label{iterated}
\|G_J\|_{L^2(E_1(\lambda),\mu_1^\lambda)}^2
\le
(1-\varepsilon_1)^{K-1-k}
\frac{\|f\|_{L^2(J,\mu_2^\lambda)}^2}{\mu_2^\lambda(J)}.
\end{equation}
In particular, for $J\in V_2(1)$,
\begin{equation}\label{level1}
\|G_J\|_{L^2(E_1(\lambda),\mu_1^\lambda)}^2
\le
(1-\varepsilon_1)^{K-2}
\frac{\|f\|_{L^2(J,\mu_2^\lambda)}^2}{\mu_2^\lambda(J)}.
\end{equation}

Write
$$
g_J=\frac{\mathcal B_h(\mathds{1}_J f)}{\mu_2^\lambda(J)}.
$$
Recall that $\varepsilon_0=\frac{-\log(1-\varepsilon_1)}{2\log M},$ which is equivalent to $(1-\varepsilon_1)^K =M^{-2K\varepsilon_0} =h^{2\varepsilon_0}.$
Hence
$$
(1-\varepsilon_1)^{K-2}
=(1-\varepsilon_1)^{-2}h^{2\varepsilon_0}.
$$
Combine it with  \eqref{level1}, and by
$\|F_J\|_{L^2(E_1(\lambda),\mu_1^\lambda)}
\le
\|G_J\|_{L^2(E_1(\lambda),\mu_1^\lambda)}$, we obtain for every
$J\in V_2(1)$
\begin{equation}\label{finalJ}
\left\|
g_J \right\|_{L^2(E_1(\lambda),\mu_1^\lambda)}  =
\|F_J\|_{L^2(E_1(\lambda),\mu_1^\lambda)}  \le(1-\varepsilon_1)^{-1}h^{\varepsilon_0}
\frac{\|f\|_{L^2(J,\mu_2^\lambda)}}
{\sqrt{\mu_2^\lambda(J)}}.
\end{equation}

Since $V_2(1)$ partitions $E_2(\lambda)$ up to
$\mu_2^\lambda$-null sets, by \eqref{finalJ}, we have
\begin{eqnarray*}
\|\mathcal B_h f\|_{L^2(E_1(\lambda),\mu_1^\lambda)}
&=&\|\sum_{J\in V_2(1)}\mathcal B_h(\mathds{1}_J f)\|_{L^2(E_1(\lambda),\mu_1^\lambda)}  \\
&=& \|\sum_{J\in V_2(1)}\mu_2^\lambda(J)\,g_J\|_{L^2(E_1(\lambda),\mu_1^\lambda)}
\\
&\le&\sum_{J\in V_2(1)}
\mu_2^\lambda(J)\,
\|g_J\|_{L^2(E_1(\lambda),\mu_1^\lambda)}\\
&\le&
(1-\varepsilon_1)^{-1}h^{\varepsilon_0}
\sum_{J\in V_2(1)}
\sqrt{\mu_2^\lambda(J)}\,
\|f\|_{L^2(J,\mu_2^\lambda)}.
\end{eqnarray*}
Since $\{J\}_{J\in V_2(1)}$ is a $\mu_2^\lambda$-partition of
$E_2(\lambda)$, we have
$$
\sum_{J\in V_2(1)} \sqrt{\mu_2^\lambda(J)} \|f\|_{L^2(J,\mu_2^\lambda)}
\le \Bigl(\sum_{J\in V_2(1)}\mu_2^\lambda(J)\Bigr)^{\frac{1}{2}}
\Bigl(\sum_{J\in V_2(1)} \|f\|_{L^2(J,\mu_2^\lambda)}^2\Bigr)^{\frac{1}{2}}=
\|f\|_{L^2(E_2(\lambda),\mu_2^\lambda)}.
$$
Combining with it, we obtain
$$
\|\mathcal B_h f\|_{L^2(E_1(\lambda),\mu_1^\lambda)}
\le
(1-\varepsilon_1)^{-1}h^{\varepsilon_0}
\|f\|_{L^2(E_2(\lambda),\mu_2^\lambda)},
$$
for all $f\in L^2(E_2(\lambda),\mu_2^\lambda)$ with
$\|f\|_{L^2(E_2(\lambda),\mu_2^\lambda)}\le 1$, and we conclude
$$
\|\mathcal B_h\|_{L^2(E_2(\lambda),\mu_2^\lambda)\to
L^2(E_1(\lambda),\mu_1^\lambda)}
\le C h^{\varepsilon_0},
$$
where $C=(1-\varepsilon_1)^{-1}$.
\end{proof}

Next,  we deduce Theorem~\ref{FUP} from Theorem~\ref{thm:lambdaD} by rescaling both fractal squares, reducing an arbitrary $h\in(0,1)$ to $\widetilde h=M^{-K}$.
\begin{proof}[Proof of Theorem~\ref{FUP}]
Fix an integer $q\ge1$ with $N^q>256\pi N^3,$
and set $\kappa=3q$ and $M=N^\kappa$. Fix $h\in(0,1)$, and choose
$K\in\mathbb N$ such that
$$
M^{-K}\le h<M^{-K+1}.
$$
Set
$$
\widetilde{h}=M^{-K}, \qquad \lambda^2 = \frac{\widetilde{h}}{h}.
$$
It is clear that $\lambda\in (M^{-\frac{1}{2}},1]$ and $\widetilde{h}\leq h$.

For Borel sets $A\subset E_1$, $B\subset E_2$, let
$$\widetilde{E_1}=\lambda E_1 = E(N,\lambda \D_1), \qquad \widetilde{\mu_1}(\lambda A)=\mu_1(A)$$
$$\widetilde{E_2}=\lambda E_2 = E(N,\lambda \D_2), \qquad \widetilde{\mu_2}(\lambda B)=\mu_2(B)$$
Equivalently, $\widetilde{\mu_i}=(\lambda)_*\mu_i$ is the pushforward
of $\mu_i$ under $x\mapsto\lambda x$.

Consider the unitary operators
$$
U_{E_1}:L^2(E_1,\mu_1)\to L^2(\widetilde{E_1},\widetilde{\mu_1}),
\qquad
(U_{E_1}f)(\widetilde{x})=f(\lambda^{-1}\widetilde{x}),
$$
$$
U_{E_2}:L^2(E_2,\mu_2)\to L^2(\widetilde{E_2},\widetilde{\mu_2}),
\qquad
(U_{E_2}f)(\widetilde{y})=f(\lambda^{-1}\widetilde{y}).
$$
Then the operator
$
\widetilde{\mathcal B}_{\widetilde{h}}= U_{E_1} \mathcal B_h U_{E_2}^{-1}:
L^{2}(\widetilde{E_2},{\widetilde{\mu_2}})\to L^{2}(\widetilde{E_1},{\widetilde{\mu_1}})
$
has the form
$$
\widetilde{\mathcal B}_{\widetilde{h}} f(\widetilde{x}) =
\int_{\widetilde{E_2}}
\exp\!\left(\frac{i\langle\widetilde{x},\widetilde{y}\rangle}{\widetilde{h}}\right)
f(\widetilde{y})\,d\widetilde{\mu_2}(\widetilde{y}).
$$

The constants $C$ and $\varepsilon_0$ in Theorem~\ref{thm:lambdaD} are
uniform in $\lambda\in(M^{-\frac{1}{2}},1]$. Moreover, scaling preserves
nonorthogonality since
$$
\langle \lambda(d-d'),\lambda(e-e')\rangle
=\lambda^2\langle d-d',e-e'\rangle
$$
for all $d,d'\in\mathcal D_1$ and $e,e'\in\mathcal D_2$. Hence, we apply
Theorem~\ref{thm:lambdaD}  to
$\widetilde{\mathcal B}_{\widetilde h}$, and the unitarity of
$U_{E_1},U_{E_2}$ gives
$$
\| \mathcal B_h \|_{L^{2}(E_2,\mu_2)\to L^{2}(E_1,\mu_1)}
= \| \widetilde{\mathcal B}_{\widetilde{h}} \|_{L^{2}(\widetilde{E_2},{\widetilde{\mu_2}})\to L^{2}(\widetilde{E_1},{\widetilde{\mu_1}})}
\leq C \widetilde{h}^{\varepsilon_0}
\leq C h^{\varepsilon_0}.
$$
\end{proof}
\begin{proof}[Proof of Theorem~\ref{thm1}]
Let $W_i=\operatorname{span}(\mathcal D_i-\mathcal D_i)$ for $i=1,2$.
Since $\#\mathcal D_i\ge2$, we have $W_i\ne\{0\}$. Hence, $E_1$ and $E_2$ are orthogonal if and only if $W_1\perp W_2$.   Since $\|\mathcal B_h\|_{L^2(E_2,\mu_2)\to L^2(E_1,\mu_1)}\le 1$, we have   $\|\mathcal B_h f\|_{L^2(E_1,\mu_1)} \le\|f\|_{L^2(E_2,\mu_2)}$ for all $f\in L^2(E_2,\mu_2)$.

Assume that $E_1$ and $E_2$ are orthogonal, so
$W_1\perp W_2$. Fix $x_0\in E_1$ and $y_0\in E_2$. For every
$x\in E_1$, it is clear that $x-x_0\in W_1$; similarly,
$y-y_0\in W_2$ for every $y\in E_2$. Hence $\langle x-x_0,y-y_0\rangle=0,$
and it follows that
$$
\langle x,y\rangle
=
\langle x,y_0\rangle+\langle x_0,y\rangle-\langle x_0,y_0\rangle,
\qquad x\in E_1,\ y\in E_2.
$$
Define
$$
f(y)=\exp\Big(-\frac{i\langle x_0,y\rangle}{h}\Big),
\qquad y\in E_2.
$$
Then $\|f\|_{L^2(E_2,\mu_2)}=1$. It follows that
$$
\begin{aligned}
\mathcal B_h f(x)
&=
\int_{E_2}
\exp\Big(\frac{i\langle x,y\rangle}{h}\Big)
\exp\Big(-\frac{i\langle x_0,y\rangle}{h}\Big)
d\mu_2(y)\\
&=
\exp\Big(
\frac{i(\langle x,y_0\rangle-\langle x_0,y_0\rangle)}{h}
\Big)\int_{E_2}d\mu_2(y)\\
&=
\exp\Big(
\frac{i(\langle x,y_0\rangle-\langle x_0,y_0\rangle)}{h}
\Big).
\end{aligned}
$$
Hence $\|\mathcal B_h f\|_{L^2(E_1,\mu_1)}=1,$ and it immediately follows that
$$
\|\mathcal B_h\|_{L^2(E_2,\mu_2)\to L^2(E_1,\mu_1)}=1.
$$

Finally, it remains to prove the geometric characterization. If $E_1$ and
$E_2$ are orthogonal, then $W_1\perp W_2$. Since $W_1,W_2$ are
nonzero subspaces of $\mathbb R^2$, they are perpendicular lines.
Moreover, $E_1\subset x_0+W_1$ and $E_2\subset y_0+W_2$, so
$E_1$ and $E_2$ are contained in perpendicular lines.

Conversely, suppose that $E_1\subset\ell_1$ and
$E_2\subset\ell_2$ for perpendicular lines $\ell_1,\ell_2$.
Fix $x\in E_1$. For any $d,d'\in\mathcal D_1$, the points
$(x+d)/N$ and $(x+d')/N$ both belong to $E_1$, hence to
$\ell_1$. Therefore $d-d'$ is parallel to $\ell_1$.
Similarly, fixing $y\in E_2$, we have that $e-e'$ is parallel to
$\ell_2$ for all $e,e'\in\mathcal D_2$. Since
$\ell_1\perp\ell_2$,
$$
\langle d-d',e-e'\rangle=0
$$
for all $d,d'\in\mathcal D_1$ and $e,e'\in\mathcal D_2$. Hence
$E_1$ and $E_2$ are orthogonal.
\end{proof}

\end{document}